\documentclass[aps,pra,notitlepage,10pt,nofootinbib,floatfix,noeprint]{revtex4-2}
\pdfoutput=1
\usepackage[utf8]{inputenc}
\usepackage[english]{babel}
\usepackage[T1]{fontenc}
\usepackage{mplmacros}
\DeclareMathOperator{\EE}{\mathbb{E}}
\DeclareMathOperator{\ytrue}{true}
\DeclareMathOperator{\yrec}{rec}
\DeclareMathOperator{\tom}{(tom)}

\begin{document}
\title{Tomography shows that the de Finetti hierarchy is complete for global inequality constraints}

\author{Martin Pl\'{a}vala}
\email{martin.plavala@itp.uni-hannover.de}
\affiliation{Institut f\"{u}r Theoretische Physik, Leibniz Universit\"{a}t Hannover, 30167 Hannover, Germany}

\begin{abstract}
Hierarchies of linear and semidefinite programs are a standard tool for polynomial optimization problems in quantum information, from entanglement detection to the security of quantum key distribution. One of them, the de Finetti hierarchy, approximates such problems by looking for a state of one system and many copies of another, symmetric under permutations of the copies. Affine local constraints, which restrict one system on its own, are easy to include in such hierarchies, since they only change the set of states of that system. On the other hand, global constraints, which couple the two systems, for example by bounding the expectation value of a joint observable on the two systems, are the hard part, and global inequality constraints have so far not been treated by hierarchies of this kind. We formulate the de Finetti hierarchy in general probabilistic theories (GPTs) with global inequality constraints that are affine in one system and polynomial in the other. We prove that this hierarchy is complete: there are states satisfying the constraints if and only if every level of the hierarchy is feasible, so if there are none, some finite level is infeasible and certifies it. The proof follows physical intuition: with many copies we can perform tomography, which singles out one term of the de Finetti representation, and since tomography is a positive procedure, the constraints hold exactly on that term, not only on average. We make this rigorous with Bernstein polynomials, which are the probabilities of measurement counts, and with the martingale of Bayesian estimates.
\end{abstract}

\maketitle

\section{Introduction}\label{sec:intro}
Linear and semidefinite programming are among the most useful tools of quantum information \cite{vandenberghe1996semidefinite, skrzypczyk2023semidefinite, tavakoli2024semidefinite}. They are used to detect entanglement, to certify steering, and to compute the secure key rates of quantum key distribution \cite{brown2021computing, araujo2023quantum, kossmann2026optimising}, among many other problems. But many problems in quantum information are not linear: they ask about polynomial functions of states, for example of a state of one system together with a state of another. Such problems are approached by hierarchies, sequences of linear or semidefinite programs that approximate the polynomial problem better and better \cite{lasserre2001global, parrilo2003semidefinite, navascues2007bounding}. These hierarchies are tools that mathematics, and optimization theory in particular, has given to quantum information.

One of the best known of these is the de Finetti hierarchy of symmetric extensions, which at level $n$ looks for a state of a system $A$ and $n$ copies of a system $B$, symmetric under permutations of the copies. It was introduced to detect entanglement \cite{doherty2002distinguishing, doherty2004complete}, and has since been used, for example, to certify high-dimensional steering \cite{de2023complete}, to bound the performance of approximate quantum error correction \cite{berta2022semidefinite}, and to characterize memory in quantum channel discrimination \cite{ohst2026characterising}. Neither the hierarchy nor the de Finetti theorem behind it is specific to density matrices: the theorem was first proved for exchangeable sequences of classical random variables, see \cite{kirsch2019elementary} for an elementary proof. De Finetti theorems are also known for conditional probability distributions \cite{christandl2009finite, arnon2015finetti}, for test spaces \cite{barrett2009finetti}, and for arbitrary cones \cite{aubrun2025monogamy}.

These hierarchies can also include constraints. Affine local constraints, which restrict the state of $A$ or the state of $B$ on its own, were included in \cite{berta2022semidefinite}, and for arbitrary compact convex sets, together with finite convergence rates, in \cite{zeiss2026finite}. Such constraints only change the set of states of one system, so once a hierarchy works for arbitrary compact convex sets, they come for free. Global constraints, which couple the two systems, for example by bounding the expectation value of a joint observable on the two systems, are a different matter, since they are not a property of either set of states. They also differ from linear constraints on a separable joint state of $A$ and $B$, which such hierarchies include easily: those hold only for a mixture of product states, while ours must hold for a single pair of states. Global equality constraints are handled by the polarization hierarchy \cite{ligthart2023inflation, plavala2025polarization, zeiss2026comment}, which extends both systems. But global inequality constraints have so far not been treated by hierarchies of this kind, and \cite{plavala2025polarization} leaves them open.

In this paper we go the other way: we use intuition from physics to prove something about these hierarchies. We take the de Finetti hierarchy, which extends only one of the two systems, and impose the global constraints at every level as inequalities that must hold on the remaining copies. The constraints may be equalities or inequalities, affine in the state of $A$ and polynomial in the state of $B$, and the state spaces may be arbitrary compact convex sets in finite dimension, as in general probabilistic theories (GPTs). We prove that this hierarchy is complete: if no pair of states satisfies the constraints, then some finite level of the hierarchy is infeasible, and this certifies that there is no solution. The hierarchy is also considerably smaller than the polarization hierarchy, since it extends only one system: written on the full tensor product, it needs exponentially fewer variables, and on permutation-invariant elements, fewer by a polynomial factor of high degree. The price is that our constraints must be affine in the state of $A$, while the polarization hierarchy allows equality constraints polynomial in both.

The proof follows the physical picture. With many copies of $B$ we can perform tomography, which singles out one term of the de Finetti representation, and since tomography is a positive procedure, the constraints hold exactly on that term. We carry this idea to the limit of infinitely many measurements, where it gives completeness. To make the proof rigorous we use the Bayesian estimate \cite{blume2010optimal, gonccalves2018bayesian} of the constrained quantity, the value of the constraint on the term singled out by the tomography, and its almost sure convergence, known in statistics as Doob's consistency theorem \cite{doob1949application, fong2023martingale}, and combine it with the bounds that the constraints give on the estimate at every level. Informationally complete measurements on every copy were used before to reduce the quantum de Finetti theorem to the classical one \cite{caves2002unknown}, and measuring some of the copies and conditioning on the outcomes is the idea behind the de Finetti theorems of \cite{brandao2017quantum}. What is new here is that the conditioned constraint stays within its bounds, and so passes to every term of the de Finetti representation.

The paper is organized as follows. In Sec.~\ref{sec:picture} we explain the idea of the proof in the language of quantum theory, so that it is clear why the hierarchy works before any measure theory appears. In Sec.~\ref{sec:setting} we leave quantum theory for GPTs, define the hierarchy with global constraints, and state our main result, the Theorem; a reader who only wants to use the hierarchy can stop there. In Sec.~\ref{sec:proof} we prove the Theorem. In Sec.~\ref{sec:outlook} we conclude and discuss open problems. In Appendix~\ref{app:lusin} we give a second proof of the Theorem, based on Lusin's theorem, which is shorter, but does not explain the mechanism behind the result, and offers no route to the extensions discussed in Sec.~\ref{sec:outlook}.

\section{The physical picture}\label{sec:picture}
The problem we aim to solve is the following: Given finitely many observables $F_i$ on $\Ha_{A} \otimes \Ha_{B}^{\otimes \ell}$ and intervals $[a_i, b_i]$, are there states $\sigma \in \dens(\Ha_{A})$ and $\omega \in \dens(\Ha_{B})$ such that
\begin{equation}\label{eq:quantum-problem}
\Tr\left(F_i (\sigma \otimes \omega^{\otimes \ell})\right) \in [a_i, b_i]
\end{equation}
for all $i$? In practice, one can always prove that such $\sigma$ and $\omega$ exist by constructing them. But how does one prove that such $\sigma$ and $\omega$ do not exist? We will construct a hierarchy of semidefinite programming problems that are increasingly better approximations of the problem at hand. If the sought after $\sigma$ and $\omega$ do not exist, this hierarchy will fail, i.e., it will be infeasible at a finite level, and it will provide us with a proof that there are no $\sigma$ and $\omega$ with the requested properties. Thus we will be able to prove that $\sigma$ and $\omega$ satisfying \eqref{eq:quantum-problem} exist by constructing them, and to prove that they do not exist by showing that a given level of the hierarchy is infeasible.

The de Finetti hierarchy that we use is backed by clear physical intuition: At level $n$ we look for a state $\rho_n \in \dens(\Ha_{A} \otimes \Ha_{B}^{\otimes n})$ of the system $A$ and $n$ copies of the system $B$ that does not change under any permutation of the copies of $B$. The copies of $B$ are then indistinguishable, and for large $n$ they behave in some ways like a system of many identical bosons. In the limit of infinitely many copies it is thus not surprising that all copies of $B$ are in the same state $\omega$, and that the whole system is in the product state $\sigma \otimes \omega \otimes \omega \otimes \omega \otimes \cdots$. But the system may have been prepared in different ways, each with some probability, and each preparation may put the copies of $B$ into a different common state. This is the content of the quantum de Finetti theorem \cite{stormer1969symmetric, hudson1976locally, caves2002unknown, christandl2007one}: a sequence of symmetric states $\rho_n$, each the marginal of the next, is of the form
\begin{equation}\label{eq:definetti-quantum}
\rho_n = \sum_\lambda p(\lambda) \sigma_\lambda \otimes \omega_\lambda^{\otimes n},
\end{equation}
where $\lambda$ labels the preparation, $p(\lambda)$ is its probability, $\sigma_\lambda \in \dens(\Ha_{A})$, and $\omega_\lambda \in \dens(\Ha_{B})$. The theorem gives an integral over the states of $B$, which we write as a sum in this section, since that is enough for the intuition. Taking $n = 1$ shows that a state of $A$ and one copy of $B$ that passes every level is separable, which is why the hierarchy converges to the set of separable states \cite{doherty2002distinguishing, doherty2004complete}. The link between this convergence and the classicality of identical bosons was made explicit in \cite{benavoli2022we}.

Now take $\rho_n$ for some $n$ much larger than $\ell$. Every term of the sum in Eq.~\eqref{eq:definetti-quantum} contains $n$ copies of the same state $\omega_\lambda$, so we can run tomography on the last $n - \ell$ copies of $B$ and find out which state they are in. We assume here that different labels give different states $\omega_\lambda$, since terms with the same $\omega_\lambda$ can be merged into one. The tomography then reveals the label $\lambda$, with a precision that grows with $n - \ell$. Which label we find is random, and we find $\lambda$ with probability $p(\lambda)$. Given the outcomes of the tomography, $A$ and the remaining $\ell$ copies of $B$ are left in a state $\rho_{n,\ell|\lambda}$ given as
\begin{equation}\label{eq:tomography-approx}
\rho_{n,\ell|\lambda} \approx \sigma_\lambda \otimes \omega_\lambda^{\otimes \ell},
\end{equation}
where $\lambda$ is now one fixed label, the one we found by tomography on the $n - \ell$ copies of $B$.

Now assume that we know, or enforce, constraints on $A$ and the first $\ell$ copies of $B$. For the observables $F_i$ and the intervals $[a_i, b_i]$ of Eq.~\eqref{eq:quantum-problem}, we require that the expectation value of every $F_i$ on $A$ and the first $\ell$ copies of $B$ lies in $[a_i, b_i]$, whatever measurement we perform on the other $n - \ell$ copies and whichever outcome we get. Then, based on Gleason's theorem and its generalizations to POVMs \cite{gleason1975measures}, we get for every $n > \ell$:
\begin{equation}\label{eq:quantum-constraint}
a_i \Tr_{A B_1 \ldots B_\ell}(\rho_n) \leq \Tr_{A B_1 \ldots B_\ell}\left((F_i \otimes \I)\rho_n\right) \leq b_i \Tr_{A B_1 \ldots B_\ell}(\rho_n).
\end{equation}
Note that the terms in the inequalities are operators on the remaining $n - \ell$ copies of $B$. It is important that the inequalities hold as operators on the remaining copies, with the partial trace of $\rho_n$ multiplying $a_i$ and $b_i$, because if we only required that the number $\Tr\left((F_i \otimes \I)\rho_n\right)$ lies in $[a_i, b_i]$, we could not condition on the outcomes of the tomography, and we would get the constraints only on average over $\lambda$, not for every term of the sum.

The tomography, as described above, is the measurement that we apply to the remaining $n - \ell$ copies of $B$, so the constraints also hold after it: $\Tr(F_i \rho_{n,\ell|\lambda}) \in [a_i, b_i]$. This holds exactly, for every $n$, while $\rho_{n,\ell|\lambda}$ approaches $\sigma_\lambda \otimes \omega_\lambda^{\otimes \ell}$ as $n$ grows. In the limit we get
\begin{equation}\label{eq:quantum-limit}
\Tr\left(F_i (\sigma_\lambda \otimes \omega_\lambda^{\otimes \ell})\right) \in [a_i, b_i]
\end{equation}
for every label $\lambda$ that the tomography finds with nonzero probability, i.e.\ for every $\lambda$ with $p(\lambda) > 0$. The constraints thus hold on each term of the sum separately, not only on their average.

So we can use this as a hierarchy: at level $n$ we look for a symmetric state $\rho_n$ that satisfies the constraints above. This hierarchy then solves the problem as follows: If such $\sigma$ and $\omega$ exist, then $\rho_n = \sigma \otimes \omega^{\otimes n}$ is symmetric and satisfies the constraints at every level $n$. Conversely, if we find a state $\rho_n$ at every level, then, by the argument above, $\sigma_\lambda$ and $\omega_\lambda$ satisfy the constraints for every $\lambda$ with $p(\lambda) > 0$. And thus if we show, using semidefinite programming, that for some $n$ there is no symmetric $\rho_n$ satisfying the constraints, then such $\sigma$ and $\omega$ do not exist.

\section{Setting}\label{sec:setting}
From now on we leave quantum theory, since we want to solve a larger class of polynomial optimization problems than the one in Sec.~\ref{sec:picture}. To do so we use the language of general probabilistic theories (GPTs) \cite{plavala2023general}. In this language the cone of positive semidefinite matrices is replaced by an arbitrary convex cone, and the density matrices by the elements of an arbitrary compact convex set. The hierarchy of Sec.~\ref{sec:picture} then makes sense not only for quantum systems, but also for other objects, such as conditional probability distributions or steering assemblages. Such objects are common in quantum information. Hierarchies of this kind were used, for example, to certify high-dimensional steering \cite{de2023complete}.

We work with compact convex sets in finite-dimensional real vector spaces, the most general finite-dimensional setting of this kind. This setting also covers affine local constraints, i.e.\ constraints on $A$ or on $B$ alone \cite{berta2022semidefinite}: they only change the compact convex set we work with. The nontrivial part is the global constraints, which couple $A$ and $B$.

We follow the construction of \cite{plavala2023general}. A state space $K$ is a compact convex subset of a finite-dimensional real vector space, with the Euclidean topology. Let $A(K)$ be the vector space of affine functions $f : K \to \RR$, and $A(K)^+ = \{f \in A(K) : f(x) \geq 0, \forall x \in K\}$ the cone of positive affine functions. $A(K)^+$ is a proper cone: it is convex, closed, generating (it spans $A(K)$), and pointed ($A(K)^+ \cap (-A(K)^+) = \{0\}$). Let $A(K)^{*}$ be the dual of $A(K)$, and $A(K)^{*+} = \{\psi \in A(K)^{*} : f(\psi) \geq 0, \forall f \in A(K)^+\}$ the dual cone, which is again proper. Let $1_K$ be the constant function, $1_K(x) = 1$ for all $x \in K$. Every $x \in K$ defines the functional $f \mapsto f(x)$ in $A(K)^{*+}$, and in this way we identify
\begin{equation}\label{eq:K}
K = \{\psi \in A(K)^{*+} : 1_K(\psi) = 1\}.
\end{equation}

For two state spaces $K_A$ and $K_B$, the minimal tensor product of the cones is
\begin{equation}\label{eq:tmin}
A(K_A)^{*+} \tmin A(K_B)^{*+} = \conv\{\psi_A \otimes \psi_B : \psi_A \in A(K_A)^{*+}, \psi_B \in A(K_B)^{*+}\},
\end{equation}
and $A(K_A)^{+} \tmin A(K_B)^{+}$ is defined in the same way. The maximal tensor product is the dual of the minimal tensor product of the dual cones,
\begin{equation}\label{eq:tmax}
A(K_A)^{*+} \tmax A(K_B)^{*+} = \{z \in A(K_A)^{*} \otimes A(K_B)^{*} : (f_A \otimes f_B)(z) \geq 0, \forall f_A \in A(K_A)^+, \forall f_B \in A(K_B)^+\}.
\end{equation}
The corresponding state spaces are $K_A \tmin K_B = \conv\{x_A \otimes x_B : x_A \in K_A, x_B \in K_B\}$ and $K_A \tmax K_B = \{z \in A(K_A)^{*+} \tmax A(K_B)^{*+} : (1_{K_A} \otimes 1_{K_B})(z) = 1\}$. For $n$ copies of $K_B$, the products $K_B^{\tmin n}$ and $K_B^{\tmax n}$ are defined in the same way, with products of $n$ elements, and so are the cones $(A(K_B)^{*+})^{\tmin n}$ and $(A(K_B)^{*+})^{\tmax n}$. In particular, $K_A \tmax K_B^{\tmax n}$ is the set of $z \in A(K_A)^{*} \otimes (A(K_B)^{*})^{\otimes n}$ with $(f_A \otimes f_1 \otimes \cdots \otimes f_n)(z) \geq 0$ for all $f_A \in A(K_A)^+$ and $f_1, \ldots, f_n \in A(K_B)^+$, and with $(1_{K_A} \otimes 1_{K_B}^{\otimes n})(z) = 1$.

We formulate the hierarchy in the maximal tensor product. One may instead use any subset of it that contains the minimal tensor product, or at least all product elements. For density matrices, for example, one takes the tensor product based on the tensor product of the underlying Hilbert spaces.

We can now state the problem and the hierarchy. Fix a positive integer $\ell$, finitely many $F_i \in A(K_A) \otimes A(K_B)^{\otimes \ell}$, and numbers $a_i \in \RR \cup \{-\infty\}$, $b_i \in \RR \cup \{+\infty\}$ with $a_i \leq b_i$. The problem is to find $x_A \in K_A$ and $x_B \in K_B$ such that
\begin{equation}\label{eq:problem}
F_i(x_A \otimes x_B^{\otimes \ell}) \in [a_i, b_i],
\end{equation}
for all $i$. Note that $a_i = b_i$, $a_i = -\infty$ and $b_i = +\infty$ are allowed. Thus, the constraints \eqref{eq:problem} include equalities and one-sided inequalities. Moreover, since $1_{K_B}(x_B) = 1$, every function that is affine in $x_A$ and polynomial of degree at most $\ell$ in $x_B$ can be written as $F_i(x_A \otimes x_B^{\otimes \ell})$ for some $F_i$, so \eqref{eq:problem} covers all such polynomial constraints.

Level $n$ of the hierarchy, for $n > \ell$, asks for $x^{(n)} \in K_A \tmax K_B^{\tmax n}$ that is invariant under all permutations of the $n$ copies of $K_B$ and satisfies, for all $i$,
\begin{equation}\label{eq:hierarchy}
a_i \left(1_{K_A} \otimes 1_{K_B}^{\otimes \ell} \otimes \id^{\otimes (n - \ell)}\right)(x^{(n)}) \leq \left(F_i \otimes \id^{\otimes (n - \ell)}\right)(x^{(n)}) \leq b_i \left(1_{K_A} \otimes 1_{K_B}^{\otimes \ell} \otimes \id^{\otimes (n - \ell)}\right)(x^{(n)}),
\end{equation}
where $\id$ is the identity map on $A(K_B)^{*}$, $u \leq v$ means that $v - u$ lies in the cone $(A(K_B)^{*+})^{\tmax (n - \ell)}$, and an infinite $a_i$ or $b_i$ means that the corresponding inequality is absent. We say that level $n$ is feasible if such an $x^{(n)}$ exists.

This is the same constraint as in Sec.~\ref{sec:picture}: $F_i$ acts on $A$ and the first $\ell$ copies of $B$, and the inequality holds as an element of the remaining $n - \ell$ copies. If, as in the note above, one uses the tensor product of the Hilbert spaces both for $x^{(n)}$ and for the remaining copies, the cone of the remaining copies is the cone of positive semidefinite operators, and \eqref{eq:hierarchy} is exactly the constraint \eqref{eq:quantum-constraint}.

\begin{theorem*}
Let $K_A$ and $K_B$ be state spaces, $\ell$ a positive integer, $F_i \in A(K_A) \otimes A(K_B)^{\otimes \ell}$ finitely many, and $a_i \in \RR \cup \{-\infty\}$, $b_i \in \RR \cup \{+\infty\}$ with $a_i \leq b_i$. There are $x_A \in K_A$ and $x_B \in K_B$ satisfying $F_i(x_A \otimes x_B^{\otimes \ell}) \in [a_i, b_i]$ for all $i$ if and only if level $n$ of the hierarchy is feasible for every $n > \ell$, that is, if and only if for every $n \in \NN$, $n > \ell$, there is $x^{(n)} \in K_A \tmax K_B^{\tmax n}$ invariant under all permutations of the $n$ copies of $K_B$ such that \eqref{eq:hierarchy} holds for all $i$.
\end{theorem*}

In other words, the hierarchy is complete: if the problem has no solution, some finite level is infeasible, and this certifies that there is no solution. One direction is straightforward: If $x_A$ and $x_B$ satisfy \eqref{eq:problem}, then $x^{(n)} = x_A \otimes x_B^{\otimes n}$ is feasible at every level. The other direction is the content of the theorem, and we prove it in the following section.

\section{Proof of the theorem}\label{sec:proof}
In this section we prove the nontrivial direction of the Theorem: if level $n$ of the hierarchy is feasible for every $n > \ell$, then there are $x_A \in K_A$ and $x_B \in K_B$ satisfying \eqref{eq:problem}.
We start with a reduction of the constraints \eqref{eq:hierarchy}. Each of them is a pair of inequalities,
\begin{equation}
\left( (F_i - a_i 1_{K_A} \otimes 1_{K_B}^{\otimes \ell}) \otimes \id^{\otimes (n - \ell)} \right)(x^{(n)}) \geq 0
\end{equation}
and
\begin{equation}
\left((b_i 1_{K_A} \otimes 1_{K_B}^{\otimes \ell} - F_i) \otimes \id^{\otimes (n - \ell)}\right)(x^{(n)}) \geq 0.
\end{equation}
An inequality is absent if $a_i$ or $b_i$ is infinite. So it is enough to prove the Theorem for finitely many constraints of the form $F(x_A \otimes x_B^{\otimes \ell}) \geq 0$, with the hierarchy constraints
\begin{equation} \label{eq:constraint}
(F \otimes \id^{\otimes(n - \ell)})(x^{(n)}) \geq 0.
\end{equation}
We will give the proof for one such $F$. This is enough because the de Finetti representation below does not depend on $F$, and for each $F$ the conclusion holds outside a set of measure zero. Finitely many such sets have measure zero together. The same argument also works for countably many constraints, but we do not pursue this, since solving a level of the hierarchy numerically requires finitely many constraints.

The proof makes the argument of Sec.~\ref{sec:picture} rigorous by giving a precise description of tomography in GPTs. Using the de Finetti theorem for cones, we will write the hierarchy as an integral over the states of $B$, and then describe the probability of the counts of the outcomes of the tomography. We will then construct a probability space that records whole runs of the experiment, argue that the law of large numbers holds on this probability space, and then define the estimate of the constraint after $n$ measurements. This estimate will be nonnegative as a consequence of the constraint \eqref{eq:constraint}. Finally, the martingale convergence theorem will show that the estimates converge, and the law of large numbers will show that the limit is the value of the constraint on the state found by tomography. This limit is nonnegative as well, which proves the theorem.

\subsection{The de Finetti representation}\label{subsec:definetti}
We now write the sequence $(x^{(n)})_{n \geq 1}$ as an integral, using the de Finetti theorem for cones. The de Finetti theorem needs a consistent sequence, in which each element is the marginal of the next. The hierarchy gives a feasible point at each level, but these points need not be related to each other, so we extract a consistent sequence from them by compactness. If every level $n > \ell$ is feasible, then there is a sequence $(x^{(n)})_{n \geq 1}$, $x^{(n)} \in K_A \tmax K_B^{\tmax n}$, of elements invariant under permutations of the copies of $K_B$, such that applying $1_{K_B}$ to the last copy of $K_B$ in $x^{(n)}$ gives $x^{(n-1)}$ for $n \geq 2$, and such that $x^{(n)}$ satisfies the constraints of level $n$ for every $n > \ell$, see \cite[Lemma~7]{aubrun2025monogamy} for a detailed argument. The constraints survive this argument, since they are closed conditions, and applying $1_{K_B}$ to additional copies of $K_B$ preserves them.

Then, according to the de Finetti theorem for cones \cite[Prop.~8]{aubrun2025monogamy}, there are a Borel probability measure $\mu$ on $K_B$ and a Borel map $\Phi : K_B \to A(K_A)^{*}$ with $\Phi(y) \in A(K_A)^{*+}$ for $\mu$-almost every $y \in K_B$, such that
\begin{equation}\label{eq:definetti}
x^{(n)} = \int_{K_B} \Phi(y) \otimes y^{\otimes n} \mu(\dd y)
\end{equation}
for every $n \geq 1$.

Since all spaces are finite dimensional, the integral is taken componentwise in a basis (equivalently, in the sense of Bochner), and linear maps can be moved inside it. The measure $\mu$ is the de Finetti measure: together with $\Phi$, it describes $x^{(n)}$ as a mixture of the product elements $\Phi(y) \otimes y^{\otimes n}$. Here $\Phi(y)$ is the corresponding element for $A$. It is positive, but not yet normalized, and we normalize it next by moving the normalization into the measure.

\begin{lemma}\label{lem:normalization}
There are a Borel probability measure $\tilde{\mu}$ on $K_B$ and a Borel map $\tilde{\Phi} : K_B \to K_A$ such that $x^{(n)} = \int_{K_B} \tilde{\Phi}(y) \otimes y^{\otimes n} \tilde{\mu}(\dd y)$ for every $n \geq 1$.
\end{lemma}
\begin{proof}
Let $t(y) = 1_{K_A}(\Phi(y))$. Then $t$ is Borel, and $t(y) \geq 0$ for $\mu$-almost every $y$, since $\Phi(y) \in A(K_A)^{*+}$  almost surely and $1_{K_A} \in A(K_A)^+$. Applying $1_{K_A} \otimes 1_{K_B}^{\otimes n}$ to $x^{(n)}$ gives:
\begin{equation}
1 = \int_{K_B} t(y) \mu(\dd y).
\end{equation}
So $\tilde{\mu}(Q) = \int_Q t(y) \mu(\dd y)$, for Borel sets $Q \subseteq K_B$, defines a Borel probability measure.

Next, if $\psi \in A(K_A)^{*+}$ and $1_{K_A}(\psi) = 0$, then $\psi = 0$, since $1_{K_A}$ is an interior point of $A(K_A)^+$. Hence $\Phi(y) = 0$ for $\mu$-almost every $y \in \{z \in K_B : t(z) = 0\}$.

Fix a state $x_* \in K_A$. We now redefine $\Phi$ so that, after normalization, it always lands in $K_A$:
\begin{equation}\label{eq:Phi-tilde}
\tilde{\Phi}(y) =
\begin{cases}
\Phi(y)/t(y) & \text{if } y \in \{z \in K_B : t(z) > 0, \Phi(z) \in A(K_A)^{*+}\}, \\
x_* & \text{otherwise.}
\end{cases}
\end{equation}
For $y$ in the first set, $\Phi(y)/t(y)$ lies in $A(K_A)^{*+}$ and $1_{K_A}(\Phi(y)/t(y)) = 1$, so it lies in $K_A$ by the identification \eqref{eq:K}. Hence $\tilde{\Phi}(y) \in K_A$ for every $y \in K_B$, not only for almost every $y$. The map $\tilde{\Phi}$ is still Borel. The first set is Borel, as the intersection of the preimage of the closed cone $A(K_A)^{*+}$ under the Borel map $\Phi$ with the preimage of $(0, \infty)$ under the Borel function $t$. On this set $\tilde{\Phi}$ is a quotient of Borel functions, and on its complement it is constant. Apart from the division by $t$, which $\tilde{\mu}$ compensates, we changed $\Phi$ only on two kinds of points: where $t(y) = 0$, which $\tilde{\mu}$ does not weigh, and on the $\mu$-null set where $\Phi(y) \notin A(K_A)^{*+}$, which is also $\tilde{\mu}$-null. So the integral does not change:
\begin{equation}\label{eq:Phi-tilde-integral}
\int_{K_B} \tilde{\Phi}(y) \otimes y^{\otimes n} \tilde{\mu}(\dd y) = \int_{\{y \in K_B : t(y) > 0\}} \Phi(y) \otimes y^{\otimes n} \mu(\dd y) = \int_{K_B} \Phi(y) \otimes y^{\otimes n} \mu(\dd y) = x^{(n)}.
\end{equation}
The first equality uses $\tilde{\mu}(\dd y) = t(y) \mu(\dd y)$: on the first set of \eqref{eq:Phi-tilde} the factor $t$ cancels, and on $\{y \in K_B : t(y) = 0\}$ the integrand is multiplied by $0$. It also drops the $\mu$-null set on which $\Phi(y) \notin A(K_A)^{*+}$. The second holds because $\Phi(y) = 0$ for $\mu$-almost every $y$ with $t(y) = 0$.
\end{proof}

From now on we write $\mu$ and $\Phi$ for $\tilde{\mu}$ and $\tilde{\Phi}$, so that $\Phi(y) \in K_A$ for all $y \in K_B$. For $y \in K_B$, let
\begin{equation}\label{eq:f}
f(y) = F\left(\Phi(y) \otimes y^{\otimes \ell}\right).
\end{equation}
The function $f$ is Borel, since $\Phi$ is Borel and $(x_A, y) \mapsto F(x_A \otimes y^{\otimes \ell})$ is continuous. It is bounded, since $\Phi(y) \in K_A$ and $K_A \times K_B$ is compact. But $f$ need not be continuous, since $\Phi$ need not be continuous.

To prove the Theorem, it is enough to show that $f(y) \geq 0$ for $\mu$-almost every $y \in K_B$. Indeed, since $\mu$ is a probability measure, there is then a $y \in K_B$ with $f(y) = F(\Phi(y) \otimes y^{\otimes \ell}) \geq 0$, so the pair $(\Phi(y), y)$ satisfies the constraint. This will also show that the limit of the hierarchy, that is, the consistent sequence $(x^{(n)})_{n \geq 1}$ extracted above, is an average over pairs that all satisfy the constraint.

\subsection{Tomography and the probability of the counts}\label{subsec:tomography}
We now describe the tomography on the copies of $B$. To do so, we measure every copy with an informationally complete measurement. This will eventually let us write down an estimate of $f(y)$ after $n$ measurements, prove that this estimate is nonnegative, and show that it converges to $f(y)$ almost surely.

A measurement with $k$ outcomes on $K_B$ is a tuple $m = (m_1, \ldots, m_k)$ with $m_i \in A(K_B)^+$ and $\sum_{i=1}^k m_i = 1_{K_B}$, where $m_i(y)$ is the probability of the outcome $i$ in the state $y$. We write $m(y) = (m_1(y), \ldots, m_k(y))$, so that $m(y) \in S_k$, where $S_k = \{\vec{p} \in \RR^k : p_i \geq 0, \sum_{i=1}^k p_i = 1\}$ is the probability simplex. The measurement is informationally complete if the affine map $m : K_B \to S_k$ is injective. Such a measurement always exists since $A(K_B)^+$ spans $A(K_B)$. So we fix an informationally complete measurement $m$.

From now on, $n$ is the number of measured copies of $B$, and the hierarchy is used at level $n + \ell$. After measuring the state $y$ $n$ times, we get a string of outcomes $w = (w_1, \ldots, w_n) \in [k]^n$, where $[k] = \{1, \ldots, k\}$, with probability
\begin{equation}\label{eq:pw}
p(w | y) = \prod_{j=1}^n m_{w_j}(y).
\end{equation}
What matters for tomography is how often each outcome occurs, rather than the exact string, since these counts give the relative frequencies that are supposed to converge to $m(y)$. For a string $w$ of any length $n$, let $\vec{v}(w) = (v_1(w), \ldots, v_k(w))$, where $v_i(w)$ is the number of times the outcome $i$ occurs in $w$. Then $\sum_{i=1}^k v_i(w) = n$, and
\begin{equation}\label{eq:pw-counts}
p(w | y) = \prod_{i=1}^k m_i(y)^{v_i(w)} = m(y)^{\vec{v}(w)},
\end{equation}
where $\vec{p}^{\vec{v}} = \prod_{i=1}^k p_i^{v_i}$ for $\vec{p} \in S_k$ and a count vector $\vec{v}$.

Since $p(w | y)$ depends on $w$ only through its counts, we work with the probability distribution of the counts, $p(\vec{v} | y)$, rather than with the distribution of the strings, $p(w | y)$. Let $\vec{v} = (v_1, \ldots, v_k)$ be nonnegative integers with $\sum_{i=1}^k v_i = n$, and $\vec{v}! = \prod_{i=1}^k v_i!$. There are exactly $n!/\vec{v}!$ strings $w$ with $\vec{v}(w) = \vec{v}$. To see this, fix one such string. Permuting its $n$ positions gives $n!$ strings, counted with multiplicity, and every string with the counts $\vec{v}$ appears among them, each exactly $\vec{v}!$ times. Hence
\begin{equation}\label{eq:pv}
p(\vec{v} | y) = \sum_{w : \vec{v}(w) = \vec{v}} p(w | y) = \frac{n!}{\vec{v}!} m(y)^{\vec{v}} = B_{\vec{v}}(m(y)),
\end{equation}
where $B_{\vec{v}}(\vec{p}) = \frac{n!}{\vec{v}!} \vec{p}^{\vec{v}}$ are the Bernstein polynomials on the simplex \cite{lorentz2012bernstein, bayad2011bernstein}. In other words, $p(\vec{v} | y)$ is the multinomial distribution with $n$ trials and outcome probabilities $m(y)$.

The Bernstein polynomials are nonnegative on $S_k$. The following lemma shows that they give the distribution of the counts with the properties one expects. For $\vec{p} = m(y)$, it says three things: $p(\vec{v} | y)$ is a probability distribution on the count vectors, the mean of the relative frequencies $\vec{v}/n$ is $m(y)$, and their variance is known and decreases as $1/n$. For a vector $\vec{v} \in \RR^k$ we write $\abs{\vec{v}} = \sum_{i=1}^k \abs{v_i}$.

\begin{lemma}\label{lem:bernstein}
For $\vec{p} \in S_k$ and $n \geq 1$,
\begin{align}
\sum_{\abs{\vec{v}} = n} B_{\vec{v}}(\vec{p}) &= 1, \label{eq:bernstein-norm} \\
\sum_{\abs{\vec{v}} = n} \frac{\vec{v}}{n} B_{\vec{v}}(\vec{p}) &= \vec{p}, \label{eq:bernstein-mean} \\
\sum_{\abs{\vec{v}} = n} \norm{\frac{\vec{v}}{n} - \vec{p}}_2^2 B_{\vec{v}}(\vec{p}) &= \frac{1}{n}\left(1 - \sum_{i=1}^k p_i^2\right) \leq \frac{k - 1}{kn}. \label{eq:bernstein-var}
\end{align}
\end{lemma}
\begin{proof}
By the multinomial theorem, $\sum_{\abs{\vec{v}} = n} B_{\vec{v}}(\vec{p}) = (p_1 + \cdots + p_k)^n = 1$, which is \eqref{eq:bernstein-norm}. This also holds for $n = 0$, where the only count vector is $\vec{v} = 0$ and $B_0 = 1$. We use this case below.

The idea of the proof of \eqref{eq:bernstein-mean} is to split off a factor $n p_i$ from $v_i B_{\vec{v}}(\vec{p})$, which leaves a Bernstein polynomial for $n - 1$ measurements. Denote $s_1, \ldots, s_k$ the vertices of $S_k$ which are the same as the canonical basis vectors, and $\vec{v} - s_i$ is $\vec{v}$ with its $i$-th component lowered by one. Let $\abs{\vec{v}} = n \geq 1$ and $v_i \geq 1$. Multiplying and dividing by $n$ gives $v_i \frac{n!}{\vec{v}!} = n \frac{(n - 1)!}{(\vec{v} - s_i)!}$. Together with $\vec{p}^{\vec{v}} = p_i \vec{p}^{\vec{v} - s_i}$, this gives
\begin{equation}\label{eq:bernstein-split}
v_i B_{\vec{v}}(\vec{p}) = n p_i B_{\vec{v} - s_i}(\vec{p}).
\end{equation}
For $v_i = 0$ the left-hand side vanishes. As $\vec{v}$ runs over the count vectors with $\abs{\vec{v}} = n$ and $v_i \geq 1$, $\vec{u} = \vec{v} - s_i$ runs over all count vectors with $\abs{\vec{u}} = n - 1$. Summing \eqref{eq:bernstein-split} and using \eqref{eq:bernstein-norm} for $n - 1$ gives
\begin{equation}\label{eq:bernstein-first}
\sum_{\abs{\vec{v}} = n} v_i B_{\vec{v}}(\vec{p}) = n p_i \sum_{\abs{\vec{u}} = n - 1} B_{\vec{u}}(\vec{p}) = n p_i.
\end{equation}
Dividing by $n$ gives \eqref{eq:bernstein-mean}. Equation \eqref{eq:bernstein-first} also holds for $n = 0$, where both sides vanish.

The idea of the proof of \eqref{eq:bernstein-var} is that the same step turns the variance into the mean for $n - 1$. Multiply \eqref{eq:bernstein-split} by $v_i - 1 = u_i$, where $\vec{u} = \vec{v} - s_i$, and sum as before. Then \eqref{eq:bernstein-first} for $n - 1$ gives
\begin{equation}\label{eq:bernstein-second}
\sum_{\abs{\vec{v}} = n} v_i(v_i - 1) B_{\vec{v}}(\vec{p}) = \sum_{\abs{\vec{v}} = n, v_i \geq 1} (v_i - 1) n p_i B_{\vec{v} - s_i}(\vec{p}) = n p_i \sum_{\abs{\vec{u}} = n - 1} u_i B_{\vec{u}}(\vec{p}) = n(n - 1) p_i^2.
\end{equation}
Hence $\sum_{\abs{\vec{v}} = n} v_i^2 B_{\vec{v}}(\vec{p}) = n(n - 1)p_i^2 + n p_i$. Expanding the square and using \eqref{eq:bernstein-first} and \eqref{eq:bernstein-norm}, we get
\begin{equation}\label{eq:bernstein-var-i}
\sum_{\abs{\vec{v}} = n} \left(\frac{v_i}{n} - p_i\right)^2 B_{\vec{v}}(\vec{p}) = \frac{n(n - 1)p_i^2 + n p_i}{n^2} - 2p_i^2 + p_i^2 = \frac{p_i(1 - p_i)}{n}.
\end{equation}
Summing over $i$ and using $\sum_i p_i = 1$ gives the equality in \eqref{eq:bernstein-var}.

Finally, using the Cauchy--Schwarz inequality we have $1 = (\sum_{i=1}^k 1 \cdot p_i)^2 \leq (\sum_{i=1}^k 1) (\sum_{i=1}^k p_i^2)$, from which $\tfrac{1}{k} \leq \sum_{i=1}^k p_i^2$ follows and which gives the bound \eqref{eq:bernstein-var}.
\end{proof}

The counts are also the outcome of a single measurement on $n$ copies of $B$: measure $m$ on every copy, and take the count vector as the outcome. Its effect for the counts $\vec{v}$ is
\begin{equation}\label{eq:ev}
e_{\vec{v}} = \sum_{w : \vec{v}(w) = \vec{v}} m_{w_1} \otimes \cdots \otimes m_{w_n}.
\end{equation}
These effects form a measurement, since $\sum_{\abs{\vec{v}} = n} e_{\vec{v}} = (m_1 + \cdots + m_k)^{\otimes n} = 1_{K_B}^{\otimes n}$, and they reproduce the probabilities of the counts, $e_{\vec{v}}(y^{\otimes n}) = B_{\vec{v}}(m(y))$. Each $e_{\vec{v}}$ is a sum of products of positive affine functions, so it is nonnegative on the cone $(A(K_B)^{*+})^{\tmax n}$, and hence on the maximal tensor product of $n$ copies of $K_B$, by the definition of the maximal tensor product.

So far the state $y$ was fixed. In the de Finetti representation it is not: the state of the copies of $B$ is distributed according to $\mu$. Measuring $n$ copies then gives the counts $\vec{v}$ with probability
\begin{equation}\label{eq:pv-mixture}
p(\vec{v}) = \int_{K_B} B_{\vec{v}}(m(z)) \mu(\dd z).
\end{equation}
We cannot restrict only to the cases where $p(\vec{v}) > 0$, because $p(\vec{v}) = 0$ could occur. For example, if $m_i(z) = 0$ for $\mu$-almost every $z$, then $p(\vec{v}) = 0$ for every $\vec{v}$ with $v_i > 0$, and so we have to treat $p(\vec{v}) = 0$ separately below.

If $p(\vec{v}) > 0$, Bayes' rule gives the probability of the state $y$ given the counts $\vec{v}$, $p(y | \vec{v}) = \tfrac{p(\vec{v} | y) p(y)}{p(\vec{v})}$, where $p(y)$ is the probability of the state $y$, given by $\mu$. Since $\mu$ is a measure rather than a function of $y$, the conditional probability is a measure as well, the posterior
\begin{equation}\label{eq:posterior}
\nu_{\vec{v}}(Q) = \frac{1}{p(\vec{v})} \int_Q B_{\vec{v}}(m(z)) \mu(\dd z)
\end{equation}
for Borel sets $Q \subseteq K_B$. So $\nu_{\vec{v}}(Q)$ is the probability that the state lies in $Q$, given the counts $\vec{v}$. It is a Borel probability measure on $K_B$, since its density $z \mapsto B_{\vec{v}}(m(z))/p(\vec{v})$ is nonnegative and continuous, and $\nu_{\vec{v}}(K_B) = 1$ by \eqref{eq:pv-mixture}. If $p(\vec{v}) = 0$, the counts $\vec{v}$ occur with probability zero, and we do not define $\nu_{\vec{v}}$.

\subsection{The probability space of runs}\label{subsec:runs}
In order to write down the estimate of $f(y)$ after $n$ measurements, we need to describe a whole run of the experiment including arbitrarily many measurements. To do so, we need a space whose points contain both the state $y$ of the copies of $B$, drawn from $\mu$, and the record of the outcomes of infinitely many measurements. In an experiment we never know $y$, only observe the outcomes. Still, $y$ has to be part of every point of the space, since we assume that the copies of $B$ are in some state $y$; we just do not know which one.

The record has to contain the outcome of every single measurement, in the order in which they were made, and not only the counts. The reason is that the record after $n + 1$ measurements must determine the record after $n$ measurements, so that what we know can only grow as we measure further. The counts do not have this property: the counts after $n + 1$ measurements do not determine the counts after $n$, since they do not say which outcome came last.

We call a run the ordered pair of a state $y$ drawn from $\mu$ and the outcomes of measuring $m$ infinitely many times. A run is thus a pair $(y, c)$, where $y \in K_B$ is the state and $c = (c_1, c_2, \ldots) \in [k]^{\NN}$, with $\NN = \{1, 2, \ldots\}$, is the record of outcomes. The space of runs is $\Omega = K_B \times [k]^{\NN}$. For a string $w \in [k]^n$, the cylinder
\begin{equation}\label{eq:cylinder}
C_w = \{c \in [k]^{\NN} : (c_1, \ldots, c_n) = w\}
\end{equation}
is the set of records that start with $w$. Let $\mathcal{S}_n$ be the $\sigma$-algebra on $[k]^{\NN}$ generated by the cylinders $C_w$ with $w \in [k]^n$, and let $\mathcal{S}$ be the $\sigma$-algebra generated by all cylinders. Every set in $\mathcal{S}_n$ is a union of cylinders of length $n$, so $\mathcal{S}_n$ consists of the events decided by the first $n$ outcomes, and $\mathcal{S}_n \subseteq \mathcal{S}_{n+1}$. We equip $\Omega$ with the product $\sigma$-algebra $\mathcal{B}(K_B) \otimes \mathcal{S}$, where $\mathcal{B}(K_B)$ is the Borel $\sigma$-algebra of $K_B$.

For a fixed state $y$, the outcomes are independent, and each has the distribution $m(y)$: whatever the first $n$ outcomes were, the next outcome is $i$ with probability $m_i(y)$. This is a probability distribution on $[k]$, since $\sum_{i=1}^k m_i(y) = 1$, which holds because $\sum_{i=1}^k m_i = 1_{K_B}$. Hence, by the Ionescu--Tulcea theorem \cite[Theorem 14.32]{klenke2013probability}, there is a probability measure $P_y$ on $([k]^{\NN}, \mathcal{S})$ such that
\begin{equation}\label{eq:Py}
P_y(C_w) = p(w | y) = \prod_{j=1}^n m_{w_j}(y)
\end{equation}
for every $n$ and every $w \in [k]^n$.

Next we want to define the probability of a set of runs. For a fixed state $y$, the probability of a set of records is given by $P_y$. The probability of a set of runs is $P_y$ averaged over $y$ with $\mu$. To write this down, for $D \in \mathcal{B}(K_B) \otimes \mathcal{S}$ and $y \in K_B$, let
\begin{equation}\label{eq:slice}
D_y = \{c \in [k]^{\NN} : (y, c) \in D\}
\end{equation}
be the slice of $D$ at $y$: the records that, together with the state $y$, form a run in $D$. We define
\begin{equation}\label{eq:P}
P(D) = \int_{K_B} P_y(D_y) \mu(\dd y).
\end{equation}
This definition makes sense only if $D_y \in \mathcal{S}$ for every $y$, so that $P_y(D_y)$ is defined, and if $y \mapsto P_y(D_y)$ is Borel, so that the integral is defined. We prove both in the lemma below. Given the lemma, $P$ is a probability measure on $(\Omega, \mathcal{B}(K_B) \otimes \mathcal{S})$. We have $P(\Omega) = 1$, and countable additivity follows from that of each $P_y$ and the monotone convergence theorem. In particular, $P(Q \times [k]^{\NN}) = \mu(Q)$ for Borel sets $Q \subseteq K_B$, so the state of a run is distributed according to the de Finetti measure. Also, $P(Q \times C) = \int_Q P_y(C) \mu(\dd y)$, hence, for every bounded Borel function $g$ on $K_B$ and every $C \in \mathcal{S}$,
\begin{equation}\label{eq:P-integral}
\int_{K_B \times C} g(y) P(\dd \, (y, c)) = \int_{K_B} g(y) P_y(C) \mu(\dd y).
\end{equation}

\begin{lemma}\label{lem:slice}
For every $D \in \mathcal{B}(K_B) \otimes \mathcal{S}$, $D_y \in \mathcal{S}$ for every $y \in K_B$, and the function $y \mapsto P_y(D_y)$ is Borel.
\end{lemma}
\begin{proof}
Both properties are easy to check for the product of a Borel set of states with a cylinder, and Dynkin's theorem carries a property that survives complements and countable disjoint unions from such products to all measurable sets. Let $\mathcal{L}$ be the set of all $D \in \mathcal{B}(K_B) \otimes \mathcal{S}$ such that $D_y \in \mathcal{S}$ for every $y \in K_B$ and $y \mapsto P_y(D_y)$ is Borel. We show two things. First, $\mathcal{L}$ contains a $\pi$-system that generates $\mathcal{B}(K_B) \otimes \mathcal{S}$; a $\pi$-system is a family of sets closed under finite intersections. Second, $\mathcal{L}$ is a $\lambda$-system: it contains $\Omega$ and is closed under complements and countable disjoint unions. Dynkin's $\pi$-$\lambda$ theorem \cite[Thm.~3.2]{billingsley1995probability} then shows that $\mathcal{L}$ contains $\mathcal{B}(K_B) \otimes \mathcal{S}$, so both claims hold for every $D$.

The $\pi$-system consists of $\emptyset$ and the sets $Q \times C_w$ and $Q \times [k]^{\NN}$, for Borel sets $Q \subseteq K_B$ and strings $w$. It is closed under intersections, since two cylinders are either disjoint or one contains the other, and it generates $\mathcal{B}(K_B) \otimes \mathcal{S}$. The slice of $Q \times C_w$ is $C_w$ for $y \in Q$ and $\emptyset$ otherwise, so $P_y((Q \times C_w)_y) = 1_Q(y) p(w | y)$. This is Borel, since $p(w | y)$ is continuous in $y$. In the same way, $P_y((Q \times [k]^{\NN})_y) = 1_Q(y)$. So the $\pi$-system lies in $\mathcal{L}$.

Now let $D \in \mathcal{L}$. Then $(\Omega \setminus D)_y = [k]^{\NN} \setminus D_y \in \mathcal{S}$, and $P_y((\Omega \setminus D)_y) = 1 - P_y(D_y)$ is Borel. Let $D^{(1)}, D^{(2)}, \ldots \in \mathcal{L}$ be disjoint. Their slices are disjoint and lie in $\mathcal{S}$, so their union lies in $\mathcal{S}$. By countable additivity of $P_y$,
\begin{equation}
P_y\left(\left(\bigcup_r D^{(r)}\right)_y\right) = \sum_r P_y(D^{(r)}_y),
\end{equation}
which is Borel as a pointwise limit of Borel functions. Finally, $\Omega = K_B \times [k]^{\NN} \in \mathcal{L}$. So $\mathcal{L}$ is a $\lambda$-system.
\end{proof}

Tomography works because, as we show now, the relative frequencies of the outcomes, that is, the counts divided by the number of measurements, converge to the probabilities $m(y)$ in almost every run. This is to be expected: measuring the same state over and over again should give relative frequencies that approach the probabilities of the outcomes. In our formulation, this is the strong law of large numbers. To state it precisely, let
\begin{equation}\label{eq:omega-tom}
\Omega^{\tom} = \left\{(y, c) \in \Omega : \lim_{n \to \infty} \frac{\vec{v}(c_1, \ldots, c_n)}{n} = m(y)\right\}
\end{equation}
be the set of runs in which the relative frequencies converge to the probabilities given by the state of the run. Since $m$ is injective, in such a run the record determines the state: $y$ is the unique state for which $m(y)$ is the limit of the relative frequencies.

\begin{lemma}\label{lem:lln}
$\Omega^{\tom} \in \mathcal{B}(K_B) \otimes \mathcal{S}$, and $P(\Omega^{\tom}) = 1$.
\end{lemma}
\begin{proof}
We first show that $\Omega^{\tom}$ is measurable. Then we show that each of its slices has $P_y$-probability one, by the strong law of large numbers. Finally, we integrate over $y$ using \eqref{eq:P}.

A sequence of vectors converges if and only if each component converges. A sequence of numbers $x_n$ converges to $x$ if and only if for every $r \in \NN$ there is an $N \in \NN$ such that $\abs{x_n - x} < 1/r$ for all $n \geq N$. Hence
\begin{equation}\label{eq:omega-tom-sets}
\Omega^{\tom} = \bigcap_{i=1}^k \bigcap_{r \in \NN} \bigcup_{N \in \NN} \bigcap_{n \geq N} \left\{(y, c) \in \Omega : \abs{\frac{v_i(c_1, \ldots, c_n)}{n} - m_i(y)} < \frac{1}{r}\right\}.
\end{equation}
Each set on the right depends on $c$ only through its first $n$ outcomes. So it is the union, over $w \in [k]^n$, of the sets $\{y \in K_B : \abs{v_i(w)/n - m_i(y)} < 1/r\} \times C_w$. The first factor is open in $K_B$, since $m_i$ is continuous, so each of these sets lies in $\mathcal{B}(K_B) \otimes \mathcal{S}$. Countable unions and intersections preserve this, so $\Omega^{\tom} \in \mathcal{B}(K_B) \otimes \mathcal{S}$.

Now fix $y \in K_B$ and $i \in [k]$. On $([k]^{\NN}, \mathcal{S}, P_y)$, let $X_j(c) = 1$ if $c_j = i$ and $X_j(c) = 0$ otherwise, for $j \in \NN$. These are simple random variables, and $\sum_{j=1}^n X_j(c) = v_i(c_1, \ldots, c_n)$. They are independent and identically distributed. Indeed, for $x_1, \ldots, x_n \in \{0, 1\}$, the event $\{X_1 = x_1, \ldots, X_n = x_n\}$ is the union of the cylinders $C_w$ over the strings $w \in [k]^n$ with $w_j = i$ exactly when $x_j = 1$. So by \eqref{eq:Py},
\begin{equation}\label{eq:iid}
P_y(X_1 = x_1, \ldots, X_n = x_n) = \sum_{w} \prod_{j=1}^n m_{w_j}(y) = \prod_{j=1}^n q(x_j),
\end{equation}
where $q(1) = m_i(y)$ and $q(0) = 1 - m_i(y)$. The second equality holds because, for each $j$ with $x_j = 0$, the sum over $w_j \neq i$ gives $\sum_{i' \neq i} m_{i'}(y) = 1 - m_i(y)$. Each $X_j$ has mean $m_i(y)$. By the strong law of large numbers \cite[Thm.~6.1]{billingsley1995probability}, $v_i(c_1, \ldots, c_n)/n \to m_i(y)$ for $P_y$-almost every $c$. The intersection of these $k$ sets of probability one is the slice $(\Omega^{\tom})_y$, so $P_y((\Omega^{\tom})_y) = 1$.

Finally, by \eqref{eq:P}, $P(\Omega^{\tom}) = \int_{K_B} P_y((\Omega^{\tom})_y) \mu(\dd y) = 1$.
\end{proof}

In what follows, we need $f$ as a function on $\Omega$. There are two natural ways to extend it, and we use both. The first evaluates $f$ on the true state of the run. Let $\Pi_{\ytrue}(y, c) = y$; the extension is $f \circ \Pi_{\ytrue}$, so that $(f \circ \Pi_{\ytrue})(y,c) = f(y)$. The second evaluates $f$ on the state found by tomography. Let $y_* \in K_B$ be a fixed state, and let
\begin{equation}\label{eq:pi-rec}
\Pi_{\yrec}(y, c) =
\begin{cases}
m^{-1}\left(\lim_{n \to \infty} \frac{\vec{v}(c_1, \ldots, c_n)}{n}\right) & \text{if the limit exists and lies in } m(K_B), \\
y_* & \text{otherwise,}
\end{cases}
\end{equation}
where $m^{-1} : m(K_B) \to K_B$ is the inverse of the injective map $m$. The extension is $f \circ \Pi_{\yrec}$. It depends on the run only through the record. Lemma~\ref{lem:lln} says that the two extensions coincide almost surely: on $\Omega^{\tom}$ the limit is $m(y)$, so $\Pi_{\yrec}(y, c) = y = \Pi_{\ytrue}(y, c)$.

Later on we will also need that $f \circ \Pi_{\yrec}$ is measurable not only with respect to $\mathcal{B}(K_B) \otimes \mathcal{S}$, but also with respect to the smaller $\sigma$-algebra $K_B \otimes \mathcal{S}$, where $K_B$ here is used as a shorthand for the trivial $\sigma$-algebra $\{\emptyset, K_B\}$.

\begin{lemma}\label{lem:frec-measurable}
$f \circ \Pi_{\yrec}$ is $K_B \otimes \mathcal{S}$-measurable.
\end{lemma}
\begin{proof}
Let $T$ be the set of records $c \in [k]^{\NN}$ for which $\lim_{n \to \infty} \vec{v}(c_1, \ldots, c_n)/n$ exists. By the Cauchy criterion,
\begin{equation}\label{eq:T}
T = \bigcap_{i=1}^k \bigcap_{r \in \NN} \bigcup_{N \in \NN} \bigcap_{n, n' \geq N} \left\{c \in [k]^{\NN} : \abs{\frac{v_i(c_1, \ldots, c_n)}{n} - \frac{v_i(c_1, \ldots, c_{n'})}{n'}} < \frac{1}{r}\right\},
\end{equation}
and each set on the right is a union of cylinders, so $T \in \mathcal{S}$. On $T$, the limit $\vec{p}(c) = \lim_{n \to \infty} \vec{v}(c_1, \ldots, c_n)/n$ is $\mathcal{S}$-measurable, as a pointwise limit of functions that are constant on cylinders. The set $m(K_B)$ is compact, as the continuous image of a compact set, and hence closed. So $T' = \{c \in T : \vec{p}(c) \in m(K_B)\} \in \mathcal{S}$. Moreover, $m^{-1}$ is affine, hence continuous. Hence $\Pi_{\yrec}$, which is $m^{-1}(\vec{p}(c))$ on $K_B \times T'$ and $y_*$ on its complement, is measurable from $(\Omega, K_B \otimes \mathcal{S})$ to $(K_B, \mathcal{B}(K_B))$. Since $f$ is Borel, $f \circ \Pi_{\yrec}$ is $K_B \otimes \mathcal{S}$-measurable.
\end{proof}

\subsection{The estimate and the martingale}\label{subsec:martingale}
We now construct the estimate of $f(y)$ after $n$ measurements, that is, our best guess of the value of the constraint on the unknown state, given the first $n$ outcomes. As a consequence of the constraint \eqref{eq:constraint}, this estimate is nonnegative for every $n$, and this is the only place where \eqref{eq:constraint} enters the proof. We then show that the estimates form a martingale, which is what lets us take the limit $n \to \infty$ in Sec.~\ref{subsec:limit}.

After $n$ measurements we have seen the outcomes $c_1, \ldots, c_n$. For a record $c \in [k]^{\NN}$, let $\vec{v}^{(n)}(c) = \vec{v}(c_1, \ldots, c_n)$ be the count vector of its first $n$ outcomes. Given these counts, the state of $B$ is distributed according to the posterior $\nu_{\vec{v}^{(n)}(c)}$. Our best estimate of $f(y)$ is therefore the average of $f$ over the posterior. So for a run $(y, c)$ and $n \geq 1$ we define
\begin{equation}\label{eq:phi}
\varphi_n(y, c) =
\begin{cases}
\displaystyle\int_{K_B} f(z) \nu_{\vec{v}^{(n)}(c)}(\dd z) = \frac{1}{p(\vec{v}^{(n)}(c))} \int_{K_B} f(z) B_{\vec{v}^{(n)}(c)}(m(z)) \mu(\dd z) & \text{if } p(\vec{v}^{(n)}(c)) > 0, \\
0 & \text{if } p(\vec{v}^{(n)}(c)) = 0.
\end{cases}
\end{equation}
The estimate $\varphi_n$ does not depend on $y$, since we do not know $y$. It depends on the run only through the counts of its first $n$ outcomes. Since $\nu_{\vec{v}^{(n)}(c)}$ is a probability measure, $\abs{\varphi_n} \leq \sup_{z \in K_B} \abs{f(z)}$. Operationally, $\varphi_n$ is the value of the constraint on $A$ and the first $\ell$ copies of $B$ conditioned on the counts, and $p(\vec{v}) \varphi_n$ is its unnormalized value, after measuring the other $n$ copies and obtaining the counts $\vec{v}$. The following lemma shows that the hierarchy ensures that this value is nonnegative using the constraint \eqref{eq:constraint}, whatever the value of $\vec{v}$.

\begin{lemma}\label{lem:positivity}
For every $n \geq 1$ and every run $(y, c) \in \Omega$, $\varphi_n(y, c) \geq 0$.
\end{lemma}
\begin{proof}
If $p(\vec{v}^{(n)}(c)) = 0$, then $\varphi_n(y, c) = 0$. So let $p(\vec{v}^{(n)}(c)) > 0$. Consider $F \otimes e_{\vec{v}^{(n)}(c)}$, where $F$ acts on $A$ and the first $\ell$ copies of $B$, and $e_{\vec{v}^{(n)}(c)}$ acts on the copies $\ell + 1, \ldots, \ell + n$. We evaluate it on level $n + \ell$ of the hierarchy in two ways.

First, by the de Finetti representation, $x^{(n+\ell)} = \int_{K_B} \Phi(z) \otimes z^{\otimes \ell} \otimes z^{\otimes n} \mu(\dd z)$. On product elements
\begin{equation}
(F \otimes e_{\vec{v}^{(n)}(c)})(\Phi(z) \otimes z^{\otimes \ell} \otimes z^{\otimes n}) = F(\Phi(z) \otimes z^{\otimes \ell}) e_{\vec{v}^{(n)}(c)}(z^{\otimes n}) = f(z) B_{\vec{v}^{(n)}(c)}(m(z)).
\end{equation}
Moving the linear map $F \otimes e_{\vec{v}^{(n)}(c)}$ inside the integral gives
\begin{equation}\label{eq:positivity-integral}
(F \otimes e_{\vec{v}^{(n)}(c)})(x^{(n+\ell)}) = \int_{K_B} f(z) B_{\vec{v}^{(n)}(c)}(m(z)) \mu(\dd z),
\end{equation}
which is $p(\vec{v}^{(n)}(c)) \varphi_n(y, c)$.

Second, $(F \otimes e_{\vec{v}^{(n)}(c)})(x^{(n+\ell)}) = e_{\vec{v}^{(n)}(c)}\left((F \otimes \id^{\otimes n})(x^{(n+\ell)})\right)$. By the constraint \eqref{eq:constraint} at level $n + \ell$, $(F \otimes \id^{\otimes n})(x^{(n+\ell)})$ lies in the cone $(A(K_B)^{*+})^{\tmax n}$. The counting effect $e_{\vec{v}^{(n)}(c)}$ is a sum of products of positive affine functions, so it is nonnegative on this cone. Hence $(F \otimes e_{\vec{v}^{(n)}(c)})(x^{(n+\ell)}) \geq 0$. Dividing by $p(\vec{v}^{(n)}(c)) > 0$ gives $\varphi_n(y, c) \geq 0$.
\end{proof}

We now know that $\varphi_n \geq 0$ for every $n$, and we want to take the limit $n \to \infty$. To do this rigorously, we show that the estimates $\varphi_n$ form a martingale. The existence of the limit then follows from the theory of martingales. That we get a martingale is not surprising. Martingales come from gambling: a martingale describes the fortune of a player in a fair game, whose expected fortune after the next round, given everything that has happened so far, is the present fortune. Tomography as we describe it is similar: with every new copy of $B$ that we measure, we gain more information about $y$, and our estimate of $f(y)$ changes, but on average it stays the same, since it already takes into account everything we expect to learn from the next copy. This martingale is an ordinary real-valued one, defined on the runs of the experiment. It is not a quantum martingale in the sense of \cite{johnson2022quantum}, whose values are operators. Bayesian estimates of this kind are used in quantum state tomography \cite{blume2010optimal, gonccalves2018bayesian}, and variants of them in \cite{d2009adaptive, mai2017pseudo}, and martingales have been used there to construct confidence regions \cite{cumitini2026anytime}.

To show that the estimates form a martingale, we need three things. First, a $\sigma$-algebra for every $n$, describing what we know after $n$ measurements; this is $K_B \otimes \mathcal{S}_n$ below. Second, a function for every $n$, which is $\varphi_n$. Third, the martingale property, which relates $\varphi_{n+1}$ to $\varphi_n$. We obtain it from the tower property of conditional expectations, by showing that every $\varphi_n$ is the conditional expectation of $f \circ \Pi_{\ytrue}$ given what we know after $n$ measurements.

What we know after $n$ measurements is described by a $\sigma$-algebra, which contains every event we could decide at that point; in other words, it captures the granularity of our information after $n$ measurements. We know the first $n$ outcomes, and we know nothing about $y$. So the events we can decide after $n$ measurements are the sets $K_B \times C$ with $C \in \mathcal{S}_n$. They form the $\sigma$-algebra $K_B \otimes \mathcal{S}_n$, where $K_B$ stands for the trivial $\sigma$-algebra $\{\emptyset, K_B\}$. If we used $\mathcal{B}(K_B) \otimes \mathcal{S}_n$ instead, we would know $y$, and the best estimate of $f(y)$ would trivially be $f(y)$ itself. Since $\mathcal{S}_n \subseteq \mathcal{S}_{n+1}$, we have $K_B \otimes \mathcal{S}_n \subseteq K_B \otimes \mathcal{S}_{n+1}$: what we know can only grow. This is where we need the runs introduced in Sec.~\ref{subsec:runs} rather than only the counts.

We recall the definitions \cite[Secs.~34 and~35]{billingsley1995probability}. Let $\mathcal{A} \subseteq \mathcal{B}(K_B) \otimes \mathcal{S}$ be a $\sigma$-algebra, and $Z$ an integrable function on $\Omega$. The conditional expectation of $Z$ given $\mathcal{A}$ is the best estimate of $Z$ from the information in $\mathcal{A}$: it is decided by that information, and it has the same average as $Z$ on every event we can decide. A conditional expectation of $Z$ given $\mathcal{A}$ is an $\mathcal{A}$-measurable integrable function $\EE[Z | \mathcal{A}]$ such that
\begin{equation}\label{eq:condexp}
\int_D \EE[Z | \mathcal{A}] \dd P = \int_D Z \dd P,
\end{equation}
for all $D \in \mathcal{A}$. $\EE[Z | \mathcal{A}]$ exists and is unique up to a set of probability zero. A sequence of integrable functions $Z_n$ is a martingale with respect to an increasing sequence of $\sigma$-algebras $\mathcal{A}_n$ if each $Z_n$ is $\mathcal{A}_n$-measurable and $\EE[Z_{n+1} | \mathcal{A}_n] = Z_n$ almost surely. We also need the tower property \cite[Thm.~34.4]{billingsley1995probability}: if $\mathcal{A} \subseteq \mathcal{A}'$, then $\EE\left[\EE[Z | \mathcal{A}'] | \mathcal{A}\right] = \EE[Z | \mathcal{A}]$ almost surely.

\begin{lemma}\label{lem:martingale}
For every $n \geq 1$, $\varphi_n = \EE[f \circ \Pi_{\ytrue} | K_B \otimes \mathcal{S}_n]$ almost surely. Hence $(\varphi_n)_{n \geq 1}$ is a martingale with respect to $(K_B \otimes \mathcal{S}_n)_{n \geq 1}$.
\end{lemma}
\begin{proof}
The function $f \circ \Pi_{\ytrue}$ is bounded and measurable, so it is integrable. The estimate, that is, the function $\varphi_n$, is bounded and $K_B \otimes \mathcal{S}_n$-measurable, since it is constant on each set $K_B \times C_w$, $w \in [k]^n$, because $\varphi_n$ depends only on $\vec{v}(w)$. Every set in $K_B \otimes \mathcal{S}_n$ is a finite disjoint union of sets of the form $K_B \times C_w$, so it is enough to check \eqref{eq:condexp} on a $K_B \times C_w$. Fix $w \in [k]^n$ and let $\varphi_n(\vec{v}(w))$ be the value of $\varphi_n$ on $K_B \times C_w$. The probability of the record and the probability of its counts differ by the number of strings with the same counts: by \eqref{eq:pw-counts} and \eqref{eq:pv}, $p(w | z) = \frac{\vec{v}(w)!}{n!} B_{\vec{v}(w)}(m(z))$. By \eqref{eq:P} and \eqref{eq:P-integral},
\begin{align}
&\int_{K_B \times C_w} \varphi_n \dd P = \varphi_n(\vec{v}(w)) \int_{K_B} p(w | z) \mu(\dd z) = \frac{\vec{v}(w)!}{n!} \varphi_n(\vec{v}(w)) p(\vec{v}(w)), \label{eq:cell} \\
&\int_{K_B \times C_w} f \circ \Pi_{\ytrue} \dd P = \int_{K_B} f(z) p(w | z) \mu(\dd z). \label{eq:cell-f}
\end{align}
If $p(\vec{v}(w)) > 0$, then by \eqref{eq:phi}
\begin{equation}
\frac{\vec{v}(w)!}{n!} \varphi_n(\vec{v}(w)) p(\vec{v}(w)) = \frac{\vec{v}(w)!}{n!} \int_{K_B} f(z) B_{\vec{v}(w)}(m(z)) \mu(\dd z)
\end{equation}
and so \eqref{eq:cell} and \eqref{eq:cell-f} coincide. If $p(\vec{v}(w)) = 0$, then $B_{\vec{v}(w)}(m(z)) = 0$ for $\mu$-almost every $z$, since $B_{\vec{v}(w)} \geq 0$. So $p(w | z) = 0$ for $\mu$-almost every $z$, and both integrals vanish.

Since $K_B \otimes \mathcal{S}_n \subseteq K_B \otimes \mathcal{S}_{n+1}$, the tower property gives $\EE[\varphi_{n+1} | K_B \otimes \mathcal{S}_n] = \EE[f \circ \Pi_{\ytrue} | K_B \otimes \mathcal{S}_n] = \varphi_n$ almost surely. So $(\varphi_n)_{n \geq 1}$ is a martingale.
\end{proof}

\subsection{The limit}\label{subsec:limit}
We now take the limit $n \to \infty$. Intuitively, as we measure more and more copies, our estimate settles down. Where it settles is the best estimate of $f(y)$ given the whole infinite record. But the whole record determines the state, by tomography, so the best estimate given the whole record is $f(y)$ itself. We make this rigorous in three steps. First, the martingale convergence theorem shows that the limit exists and is the conditional expectation of $f \circ \Pi_{\ytrue}$ given the whole record. Second, this conditional expectation is $f \circ \Pi_{\yrec}$, the value of $f$ on the state found by tomography. Third, by the law of large numbers, this is $f \circ \Pi_{\ytrue}$, the value of $f$ on the true state.

We start with the existence of the limit. The $\sigma$-algebras $K_B \otimes \mathcal{S}_n$ increase with $n$, and together they generate $K_B \otimes \mathcal{S}$, since $\mathcal{S}$ is generated by the cylinders and every cylinder lies in some $\mathcal{S}_n$. By Lemma~\ref{lem:martingale} and the martingale convergence theorem in the form \cite[Thm.~35.6]{billingsley1995probability}, applied to the bounded function $f \circ \Pi_{\ytrue}$,
\begin{equation}\label{eq:limit}
\lim_{n \to \infty} \varphi_n = \varphi_\infty \text{ almost surely},
\end{equation}
where
\begin{equation}\label{eq:phi-infty}
\varphi_\infty = \EE[f \circ \Pi_{\ytrue} | K_B \otimes \mathcal{S}].
\end{equation}

To show that $\varphi_\infty = f \circ \Pi_{\yrec}$ almost surely, let $D \in K_B \otimes \mathcal{S}$. By \eqref{eq:condexp}, and since $f \circ \Pi_{\ytrue} = f \circ \Pi_{\yrec}$ almost surely by Lemma~\ref{lem:lln},
\begin{equation}\label{eq:identify-limit}
\int_D \varphi_\infty \dd P = \int_D f \circ \Pi_{\ytrue} \dd P = \int_D f \circ \Pi_{\yrec} \dd P.
\end{equation}
$\varphi_\infty$ is integrable and $K_B \otimes \mathcal{S}$-measurable by \eqref{eq:phi-infty}, while $f \circ \Pi_{\yrec}$ is integrable and $K_B \otimes \mathcal{S}$-measurable by Lemma~\ref{lem:frec-measurable}. So if their integrals coincide over all measurable sets, then $\varphi_\infty = f \circ \Pi_{\yrec}$ almost surely \cite[§25, Theorem E]{halmos1976measure}.

Finally, we show that the limit is $f(y)$. By Lemma~\ref{lem:lln}, $f \circ \Pi_{\yrec} = f \circ \Pi_{\ytrue}$ almost surely. Together with \eqref{eq:limit} and \eqref{eq:phi-infty}, $\lim_{n \to \infty} \varphi_n(y, c) = f(y)$ for $P$-almost every run $(y, c)$.

We can now finish the proof of the Theorem. By Lemma~\ref{lem:positivity}, $\varphi_n(y, c) \geq 0$ for every run and every $n$, so the limit is nonnegative wherever it exists. Hence $f(y) \geq 0$ for $P$-almost every run, that is, $P(\{y \in K_B : f(y) < 0\} \times [k]^{\NN}) = 0$. Since $P(Q \times [k]^{\NN}) = \mu(Q)$ for Borel sets $Q$, this gives $\mu(\{y \in K_B : f(y) < 0\}) = 0$.

\section{Conclusions}\label{sec:outlook}
We formulated the de Finetti hierarchy in GPTs with global inequality constraints, affine in the state of one system and polynomial in the state of the other, and proved that it is complete: if the constraints have no solution, some finite level of the hierarchy is infeasible. But, more importantly, the proof shows why the hierarchy works. The constraints are imposed so that they survive any measurement on the remaining copies, tomography on these copies singles out one term of the de Finetti representation, and so the constraints hold exactly on that term. Here intuition from physics not only explained a result about a hierarchy, but gave its proof.

Several problems remain open. The main one is the behaviour at finite levels. The estimate in our proof lies within the bounds of the constraints at every finite level, not only in the limit. This alone gives no rate, since the convergence of a martingale has none. But the proof may connect finite levels of the hierarchy with confidence regions for tomography after finitely many measurements \cite{de2024user}, which can be built from martingales \cite{cumitini2026anytime}. One can also ask whether constraints polynomial in both systems can be handled. A constraint that is not affine in the state of $A$ cannot even be stated with a single copy of $A$, so it requires extending both systems, as in the polarization hierarchy. It is open whether that hierarchy, with inequality constraints imposed on the remaining copies of both systems, is complete.

Finally, the proof technique may be useful on its own. If the state of $A$ in the de Finetti representation can be chosen to depend continuously on the state of $B$, the constrained quantity is a continuous function of the state of $B$, and the Theorem has a shorter proof. The posteriors act as an approximate identity: integrating a continuous function against them gives approximately its value at the true state. In general the state of $A$ is only a Borel function of the state of $B$, and the argument for continuous functions does not apply directly. The tomographic proof presented here needs no continuity at all, so it may help to extend other results on approximate identities.

\section*{AI Use Disclosure}
I used large language models (Claude Sonnet 4.6 and Claude Opus 5.5 with high effort, Anthropic) to assist with literature search, suggesting parts of the proofs, and drafting and editing text. I directed this work and checked all of the proofs myself. I take full responsibility for the content of this paper.

\begin{acknowledgments}
I am thankful to Gereon Ko\ss{}mann for discussions, from which the idea for this work came.
I acknowledge support from the Niedersächsisches Ministerium für Wissenschaft und Kultur.
\end{acknowledgments}

\bibliography{citations}


\appendix

\section{A proof via Lusin's theorem}\label{app:lusin}
In this appendix we give a second proof of the nontrivial direction of the Theorem. It starts from the same objects as Sec.~\ref{sec:proof}: the de Finetti representation $x^{(n)} = \int_{K_B} \Phi(y) \otimes y^{\otimes n} \mu(\dd y)$ with $\Phi(y) \in K_A$ from Lemma~\ref{lem:normalization}, the bounded Borel function $f$ of Eq.~\eqref{eq:f}, the informationally complete measurement $m$, and the counting effects $e_{\vec{v}}$ of Eq.~\eqref{eq:ev}. As in Sec.~\ref{sec:proof}, we treat one constraint of the form \eqref{eq:constraint}. We show that $f(z) \geq 0$ for $\mu$-almost every $z \in K_B$, in four steps. First, the constraint at level $n + \ell$ survives every outcome of the counting measurement on $n$ copies of $B$. Second, Bernstein polynomials approximate every continuous function on the simplex uniformly. Third, together with the Tietze extension theorem, the first two steps give $\int f g \dd\mu \geq 0$ for every continuous $g \geq 0$ on $K_B$. Fourth, Lusin's theorem extends this to the indicator function of the set where $f$ is negative.

Let $n \geq 1$, and let $\vec{v}$ be a count vector with $\abs{\vec{v}} = n$. Moving the linear map $F \otimes e_{\vec{v}}$ inside the de Finetti integral at level $n + \ell$ gives
\begin{equation}\label{eq:lusin-counts}
0 \leq (F \otimes e_{\vec{v}})(x^{(n+\ell)}) = \int_{K_B} f(z) B_{\vec{v}}(m(z)) \mu(\dd z)
\end{equation}
since $(F \otimes e_{\vec{v}})(x^{(n+\ell)}) = e_{\vec{v}}\left((F \otimes \id^{\otimes n})(x^{(n+\ell)})\right)$. To use this, we weight the outcome $\vec{v}$ with the value of a function at the relative frequencies $\vec{v}/n$. Let $h : S_k \to \RR$ be continuous, and for $n \geq 1$ let
\begin{equation}\label{eq:lusin-hn}
h_n(\vec{p}) = \sum_{\abs{\vec{v}} = n} h(\vec{v} / n) B_{\vec{v}}(\vec{p}).
\end{equation}
Operationally, $h_n(\vec{p})$ is what we get if we measure $n$ times on a state with outcome probabilities $\vec{p}$, evaluate $h$ at the observed relative frequencies $\vec{v}/n$, and average over the outcomes. Since the relative frequencies concentrate around $\vec{p}$, we expect $h_n(\vec{p})$ to approach $h(\vec{p})$.

We now show that $\sup_{\vec{p} \in S_k} \abs{h_n(\vec{p}) - h(\vec{p})} \to 0$ as $n \to \infty$. Every $\vec{v}/n$ lies in $S_k$, so $h_n$ is well defined. Since $S_k$ is compact, $h$ is bounded, $M = \sup_{\vec{q} \in S_k} \abs{h(\vec{q})} < \infty$, and uniformly continuous. Fix $\varepsilon > 0$, and let $\delta > 0$ be such that $\abs{h(\vec{q}) - h(\vec{p})} < \varepsilon$ whenever $\norm{\vec{q} - \vec{p}}_2 < \delta$. Fix $\vec{p} \in S_k$. By the normalization \eqref{eq:bernstein-norm}, $h(\vec{p}) = \sum_{\abs{\vec{v}} = n} h(\vec{p}) B_{\vec{v}}(\vec{p})$, so
\begin{equation}
h_n(\vec{p}) - h(\vec{p}) = \sum_{\abs{\vec{v}} = n} \left(h(\vec{v}/n) - h(\vec{p})\right) B_{\vec{v}}(\vec{p}).
\end{equation}
We split the sum into the count vectors with $\norm{\vec{v}/n - \vec{p}}_2 < \delta$ and the rest. In the first part, each difference is smaller than $\varepsilon$ in absolute value. Since $B_{\vec{v}}(\vec{p}) \geq 0$ and the $B_{\vec{v}}(\vec{p})$ sum to $1$, the first part is at most $\varepsilon$ in absolute value. In the second part, each difference is at most $2M$ in absolute value, and $1 \leq \norm{\vec{v}/n - \vec{p}}_2^2 / \delta^2$. So by the variance bound \eqref{eq:bernstein-var},
\begin{equation}
\sum_{\norm{\vec{v}/n - \vec{p}}_2 \geq \delta} B_{\vec{v}}(\vec{p}) \leq \frac{1}{\delta^2} \sum_{\abs{\vec{v}} = n} \norm{\frac{\vec{v}}{n} - \vec{p}}_2^2 B_{\vec{v}}(\vec{p}) \leq \frac{k - 1}{k n \delta^2},
\end{equation}
and the second part is at most $2M(k-1)/(kn\delta^2)$ in absolute value. Hence $\abs{h_n(\vec{p}) - h(\vec{p})} \leq \varepsilon + 2M(k-1)/(kn\delta^2)$. The right-hand side does not depend on $\vec{p}$, and it is smaller than $2\varepsilon$ for all large enough $n$.

Next, let $g : K_B \to \RR$ be continuous with $g \geq 0$. We show that $\int_{K_B} f(z) g(z) \mu(\dd z) \geq 0$. We first write $g$ as a function of the outcome probabilities $m(z)$. The inverse $m^{-1} : m(K_B) \to K_B$ is affine, hence continuous, since everything is finite dimensional. The set $m(K_B)$ is compact, as the continuous image of a compact set, hence closed in $S_k$. So $g \circ m^{-1}$ is continuous on the closed set $m(K_B)$, with values in $[0, \sup g]$. By the Tietze extension theorem \cite[Thm.~35.1]{munkres2000topology}, it extends to a continuous function $h : S_k \to [0, \sup g]$. Then $h \geq 0$ and $h(m(z)) = g(z)$ for all $z \in K_B$. With $h_n$ as in \eqref{eq:lusin-hn},
\begin{equation}
\int_{K_B} f(z) h_n(m(z)) \mu(\dd z) = \sum_{\abs{\vec{v}} = n} h(\vec{v}/n) \int_{K_B} f(z) B_{\vec{v}}(m(z)) \mu(\dd z) \geq 0,
\end{equation}
since the sum is finite, $h(\vec{v}/n) \geq 0$, and each integral is nonnegative by \eqref{eq:lusin-counts}. Since $\mu$ is a probability measure and $h(m(z)) = g(z)$,
\begin{equation}
\abs{\int_{K_B} f(z) h_n(m(z)) \mu(\dd z) - \int_{K_B} f(z) g(z) \mu(\dd z)} \leq \sup_{z \in K_B} \abs{f(z)} \sup_{\vec{p} \in S_k} \abs{h_n(\vec{p}) - h(\vec{p})},
\end{equation}
which goes to $0$, as we have shown above. So $\int f g \dd\mu$ is a limit of nonnegative numbers, and it is nonnegative.

It remains to pass from continuous functions to the indicator function of the set where $f$ is negative. A Borel function need not be continuous, but by Lusin's theorem it is continuous on a compact set that carries almost all of the measure. Let $N = \{z \in K_B : f(z) < 0\}$. It is a Borel set, since $f$ is Borel. Let $\varepsilon > 0$. The set $K_B$ is a compact subset of a finite dimensional space, so it is a complete separable metric space. Hence $\mu$ is a Radon measure \cite[Vol.~II, Thm.~7.1.7]{bogachev2007measure}. By Lusin's theorem \cite[Vol.~II, Thm.~7.1.13]{bogachev2007measure}, there is a compact set $C_\varepsilon \subseteq K_B$ with $\mu(K_B \setminus C_\varepsilon) < \varepsilon$ such that the restriction of $1_N$ to $C_\varepsilon$ is continuous. By the Tietze extension theorem \cite[Thm.~35.1]{munkres2000topology}, this restriction extends to a continuous function $g_\varepsilon : K_B \to [0, 1]$. Since $g_\varepsilon = 1_N$ on $C_\varepsilon$,
\begin{equation}
\int_N f(z) \mu(\dd z) = \int_{K_B} f(z) g_\varepsilon(z) \mu(\dd z) + \int_{K_B \setminus C_\varepsilon} f(z) \left(1_N(z) - g_\varepsilon(z)\right) \mu(\dd z).
\end{equation}
The first integral is nonnegative, as we have just shown, since $g_\varepsilon$ is continuous and $g_\varepsilon \geq 0$. In the second, $\abs{1_N - g_\varepsilon} \leq 1$, so it is at least $-\varepsilon \sup_{z \in K_B} \abs{f(z)}$. Hence $\int_N f \dd\mu \geq -\varepsilon \sup_{z \in K_B} \abs{f(z)}$ for every $\varepsilon > 0$, and so $\int_N f \dd\mu \geq 0$. But $f < 0$ on $N$, so this integral would be negative if $\mu(N) > 0$. Therefore $\mu(N) = 0$.

\end{document}